\documentclass[a4paper,11pt]{article}
\usepackage[margin=1in]{geometry}
\usepackage{amsmath,amsthm,amssymb}
\usepackage{graphicx}
\usepackage{tikz}
\usepackage[T1]{fontenc}
\usepackage{lmodern,microtype}
\usepackage[colorlinks=true, allcolors=blue!50!black]{hyperref}
\usepackage{xcolor}
\usepackage[sort,numbers]{natbib}
\usepackage{aliascnt}
\usepackage[capitalise,noabbrev]{cleveref}
\newtheorem{theorem}{Theorem}
\newaliascnt{lemma}{theorem}
\newtheorem{lemma}[lemma]{Lemma}
\aliascntresetthe{lemma}
\newaliascnt{conj}{theorem}
\newtheorem{conj}[conj]{Conjecture}
\aliascntresetthe{conj}
\newaliascnt{proposition}{theorem}

\aliascntresetthe{proposition}
\newaliascnt{corollary}{theorem}
\newtheorem{corollary}[corollary]{Corollary}
\aliascntresetthe{corollary}
\crefname{conj}{Conjecture}{Conjectures}
\Crefname{conj}{Conjecture}{Conjectures}
\usepackage[bottom]{footmisc}
\usepackage{float}

\renewcommand{\geq}{\geqslant}
\renewcommand{\leq}{\leqslant}

\title{\bf A bounded degree counterexample to\\ the Weak Coarse Menger Conjecture}

\author{%
    Marc Distel\thanks{Faculty of Mathematics and Computer Science, Jagiellonian University, Krak\'ow, Poland (\nolinkurl{marc.distel@uj.edu.pl}). Research supported by the National Science Center
of Poland under grant UMO-2023/05/Y/ST6/00079 within the WEAVE-UNISONO program.}\qquad
    Maximilian Gorsky\thanks{Discrete Mathematics Group, Institute for Basic Science, Daejeon, South Korea
        (\nolinkurl{m.gorsky@pm.me}).
        Supported by the Institute for Basic Science (IBS-R029-C1).}\qquad
    Kevin Hendrey\thanks{School of Mathematics, Monash University, Melbourne, Australia
        (\nolinkurl{Kevin.Hendrey1@monash.edu}).
        Research supported by the Australian Research Council.}\\[1ex]
    Robert Hickingbotham\thanks{D\'epartement d'Informatique, Universit\'e libre de Bruxelles, Brussels, Belgium
        (\nolinkurl{robert.hickingbotham@ulb.be}).}\qquad
    Florian Lehner\thanks{Department of Mathematics, University of Auckland, Auckland, New Zealand
        (\nolinkurl{florian.lehner@auckland.ac.nz}).}\qquad
    Raphael Steiner\thanks{Department of Mathematics, ETH Z\"urich, Switzerland
        (\nolinkurl{raphaelmario.steiner@math.ethz.ch}).
        Research supported by the SNSF Ambizione Grant No.~216071.}\\[1ex]
    Sebastian Wiederrecht\thanks{School of Computing, KAIST, Daejeon, South Korea
        (\nolinkurl{wiederrecht@kaist.ac.kr}).
        Supported by the NRF South Korea (RS-2026-25605318)
        and by the Institute for Basic Science (IBS-R029-C1).}\qquad
    Jung Hon Yip\thanks{School of Mathematics, Monash University, Melbourne, Australia
        (\nolinkurl{junghon.yip@monash.edu}).
        Supported by a Monash Graduate Scholarship.}%
}

\begin{document}
\maketitle

\begin{abstract}
The Weak Coarse Menger Conjecture asks if, for all integers $k, d \geq 1$, there exist $m, \ell > 0$ such that
for every graph $G$ and every $S,T \subseteq V(G)$, either there are
$k$ paths between $S$ and $T$ pairwise at distance at least $d$, or
there is a set $X \subseteq V(G)$ with $|X| \leq m$ such that every
path between $S$ and $T$ contains a vertex at distance at most $\ell$
from some vertex of $X$.
This conjecture was first proposed and later disproved by Nguyen, Scott, and Seymour [\emph{arXiv}, 2025] for $k = d = 3$. However, they noted that their counterexample seems to necessarily contain at least one vertex of high degree, and suggested that the Weak Coarse Menger Conjecture may be true for bounded degree graphs. This was also explicitly conjectured earlier by Hendrey, Norin, Steiner and Turcotte [\emph{Electron. J. Combin.}, 2024].

We disprove the Weak Coarse Menger Conjecture even for bounded degree graphs. Our disproof is self-contained and notably simpler, providing counterexamples with maximum degree $5$ and $k=d=3$.
A slight modification of our construction gives counterexamples with
maximum degree $3$, $k=3$, and $d=9$.
\end{abstract}

\newpage

\section{Introduction}

Menger's theorem is a classic result that underpins much of (structural) graph theory \cite{AharoniThomassen1989,Schrijver1994Rambling,Thomassen2008MengerKuratowski,Diestel2025GraphTheory} and is one of the earliest packing-covering duality theorems in the vein of what is now known as the Erd\H{o}s-P\'osa property (see \cite{RaymondT2017Recent} for reference).
A common formulation goes as follows:
\begin{theorem}[Menger's Theorem \citep{Menger27}]
    Let $k \geq 1$ be an integer, and let $G$ be a graph and let $S, T \subseteq V(G)$. Then either
    \begin{itemize}
        \item there are $k$ vertex-disjoint paths $S$-$T$ paths; or
        \item there is a set $X$ with $|X| \leq k -1$ such that every $S$-$T$-path contains a vertex of $X$.
    \end{itemize}
\end{theorem}
It is therefore unsurprising that one of the core goals within the recently emerging Coarse Graph Theory is to find analogues of Menger's theorem, which could then be used to prove stronger structural results.
Coarse Graph Theory \citep{Manning05,HJ25,DGHLMM26,ABBD26,AG26,AJ25,Dav25} itself is concerned with the large-scale geometric structure of graphs and seeks to generalise classical structural results to the coarse setting.

One of the earliest coarse analogues of Menger’s theorem is the Coarse Menger Conjecture, proposed by \citet*{AHJKW23} and independently by \citet{GP23}.

\begin{conj}[Coarse Menger Conjecture \citep{AHJKW23,GP23}]\label{conj:coarse-menger}
    For all integers $k, d \geq 1$ there exists $\ell > 0$ with the following property.
    Let $G$ be a graph and let $S, T \subseteq V(G)$.
    Then either
    \begin{itemize}
        \item there are $k$ paths between $S$ and $T$, pairwise at distance at least $d$; or
        \item there is a set $X \subseteq V(G)$ with $|X| \leq k-1$ such that every path between $S$ and $T$ contains a vertex at distance at most $\ell$ from some vertex of $X$.
    \end{itemize}
\end{conj}
\cref{conj:coarse-menger} is known to hold in certain settings. It is true for $k=2$ \citep{AHJKW23,GP23,NSS24},
true for graphs drawn on the plane with $S$ and $T$ on the outer face \citep{NSS25Disc}, and true for graphs with bounded pathwidth \citep{DNSS25}. 
However, \citet*{NSS24} showed that it is false for $k\geq 3$. They gave a counterexample with $d = k = 3$ and maximum degree at most $3$.
The failure of this conjecture did not extinguish interest in this topic.
Instead weaker candidates emerged, the most prominent of which being the Weak Coarse Menger Conjecture, proposed by Nguyen, Scott, and Seymour \cite{NSS24}, which allows for $|X|$ to be larger than $k-1$.

\begin{conj}[Weak Coarse Menger Conjecture \citep{NSS24}]\label{conj:weak-coarse-menger}
    For all integers $k, d \geq 1$ there exist $m, \ell > 0$ with the following property.
    Let $G$ be a graph and let $S, T \subseteq V(G)$.
    Then either
    \begin{itemize}
        \item there are $k$ paths between $S$ and $T$, pairwise at distance at least $d$; or
        \item there is a set $X \subseteq V(G)$ with $|X| \leq m$ such that every path between $S$ and $T$ contains a vertex at distance at most $\ell$ from some vertex of $X$.
    \end{itemize}
\end{conj}
On the positive side, \cref{conj:weak-coarse-menger} is now known to be true for graphs embeddable in a fixed surface \citep{BPP26} and every proper minor-closed family \citep{Liu26}.
It also holds when $S$-$T$ paths are replaced with $A$-paths (these are paths that start and end in a set $A \subseteq V(G)$); see \citep{DGHLMM26} and also \citep{HJ25} for the $d=2$ case.
However, in its full generality \cref{conj:weak-coarse-menger} was again disproved by Nguyen et al.\ \cite{NSS25}, once more with $d = k = 3$.

The failure of even this weakened form raises the question of how far the conjecture must be weakened to hold.
When discussing their counterexample, \citet{NSS25} remark that it ``can easily be modified into a counterexample with only one vertex of degree more than three'', but that they ``don't see how to fix this last vertex''.
It is thus natural to ask if a Coarse Menger theorem holds for graphs of bounded maximum degree.

This was conjectured both by \citet[Conjecture 4]{HNST24} and \citet{NSS25}.
One motivation for this is that bounded degree is known to help in finding paths that are pairwise at distance at least two.
Indeed, the following was proved independently by both \citet{HNST24} and \citet{GKL23}.
 
\begin{theorem}\label{thm:bdd-induced-menger}
    For every integer $\Delta \geq 1$ there exists $C = C(\Delta) > 0$ such that the following holds. Let $G$ be a graph with maximum degree at most $\Delta$, let $k \geq 1$ be an integer, and let $S, T \subseteq V(G)$. Then either
    \begin{itemize}
        \item there are $k$ paths between $S$ and $T$, pairwise at distance at least two; or
        \item there is a set $X \subseteq V(G)$ with $|X| \leq Ck$ such that every path between $S$ and $T$ contains a vertex of $X$.
    \end{itemize}
\end{theorem}
In graphs of maximum degree at most $\Delta$, every ball of radius $\ell$ has at most $(\Delta+1)^\ell$ vertices, so for $d=2$ the second outcome of \cref{conj:coarse-menger} implies that of \cref{thm:bdd-induced-menger}.
One may therefore reasonably wonder if `distance at least two' can be replaced by `distance at least $d$' in \cref{thm:bdd-induced-menger}.

\begin{conj}[Weak Coarse Menger Conjecture for bounded degree graphs \citep{NSS25,HNST24}]\label{conj:bdd-weak-coarse-menger}
    For all integers $k,d,\Delta\geq 1$ there exist integers $m,\ell\geq 1$ with the following property. Let $G$ be a graph with maximum degree at most $\Delta$, and let $S,T\subseteq V(G)$. Then either
    \begin{itemize}
        \item there are $k$ paths between $S$ and $T$, pairwise at distance at least $d$; or
        \item there is a set $X \subseteq V(G)$ with $|X| \leq m$ such that every path between $S$ and $T$ contains a vertex at distance at most $\ell$ from some vertex of $X$.
    \end{itemize}
\end{conj}
The main result of this paper is a disproof of \cref{conj:bdd-weak-coarse-menger}. We provide a counterexample that has maximum degree $5$ for $d = 3$ and $k = 3$.
These are the smallest possible values of $d$ and $k$ for a
counterexample, since the conjecture holds for $d \leq 2$ (\cref{thm:bdd-induced-menger}) and $k\leq 2$ (see \citep[Theorem~2]{AHJKW23} and \citep[Theorem~8.1]{GP23}).

\begin{theorem}
    \label{cteg1}
    For every integer $m, \ell \geq 1$, there exists a graph $G$ with maximum degree $5$ and sets $S, T \subseteq V(G)$ such that:
    \begin{itemize}
        \item $G$ does not have three paths between $S$ and $T$, pairwise at distance at least $3$;
        \item $G$ does not contain a set $X \subseteq V(G)$ with $|X| \leq m$ such that every path between $S$ and $T$ contains a vertex at distance at most $\ell$ from some vertex of $X$.
    \end{itemize}
\end{theorem}
The counterexample we provide disproves the stronger \cref{conj:coarse-menger,conj:weak-coarse-menger} as a trivial consequence. 
Our disproof is self-contained and notably simpler, whereas the disproof of \cref{conj:weak-coarse-menger} by \citet{NSS25} relies on facts about the graphs they present in \cite{NSS24}.\footnote{See the proof of (2.1) and (2.2) in \cite{NSS25}, which both invoke \cite{NSS24}.}  

In fact, our construction can be modified to give a counterexample to \cref{conj:bdd-weak-coarse-menger} with maximum degree $3$, $k = 3$, and $d = 9$.
\begin{theorem}
    \label{cteg2}
    For every integer $m, \ell \geq 1$, there exists a graph $G$ with maximum degree $3$ and sets $S, T \subseteq V(G)$ such that:
    \begin{itemize}
        \item $G$ does not have three paths between $S$ and $T$, pairwise at distance at least $9$;
        \item $G$ does not contain a set $X \subseteq V(G)$ with $|X| \leq m$ such that every path between $S$ and $T$ contains a vertex at distance at most $\ell$ from some vertex of $X$.
    \end{itemize}
\end{theorem}
\section{The Counterexample}
\label{sec:counterexample}
Let $S$ be a set with a linear ordering $\prec$.
We write $a\prec b$ if $a$ comes before $b$ in this ordering,
and $a\preceq b$ if $a\prec b$ or $a=b$.

For a graph $G$ with $S\subseteq V(G)$ equipped with a linear ordering $\prec$, let $P$ and $Q$ be (possibly one-vertex) paths in $G$
with endpoints in $S$, labelled
$a\preceq b$ and $c\preceq d$, respectively.
We say that $P$ and $Q$ \emph{cross} with respect to $\prec$ if
$a\prec c\prec b\prec d$ or $c\prec a\prec d\prec b$.
We say that $P$ \emph{nests inside} $Q$ with respect to $\prec$ if
$c\prec a\preceq b\prec d$.
The paths $P$ and $Q$ \emph{nest} with respect to $\prec$ if one nests inside the other.
Note that two paths may neither cross nor nest, for example if their endpoints are found in the order $a\preceq b\preceq c\preceq d$.

\begin{figure}
    \centering
    \includegraphics[width=\textwidth]{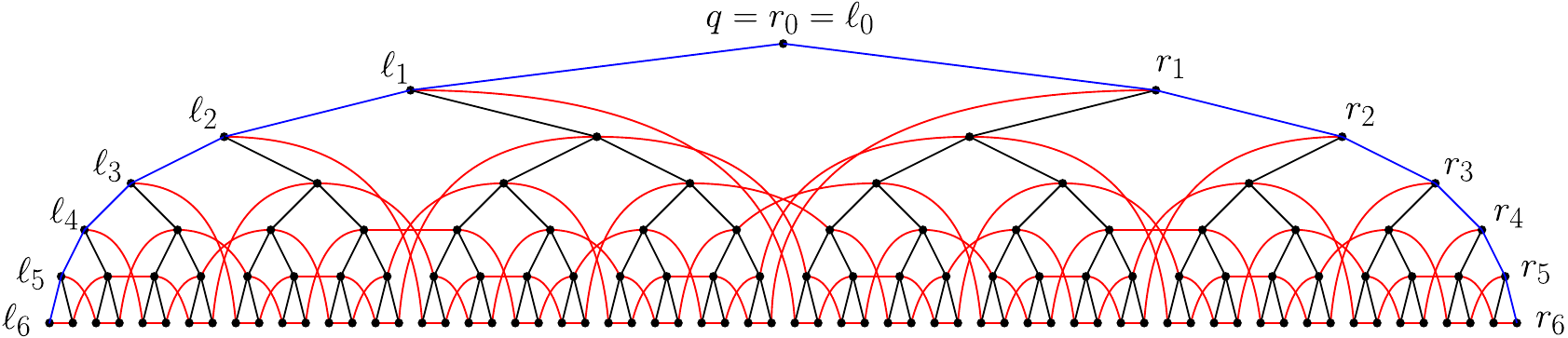}
    \caption{The counterexample, $G_n$, for $n = 6$. The tree edges are in black or blue and the matching edges are in red. The vertices on the blue path constitute the boundary.}
\label{fig:example}
\end{figure}

For each integer $n \geq 0$, we define a graph $G_n$.
Let $T_n$ be a complete binary tree of height $n$.
For each $v \in V(T_n)$, let $n_v$ be the distance from $v$ to the nearest leaf.
For each non-leaf vertex $v$, let $p_{v,1}$ be the left child of $v$ and let $p_{v,i+1}$ be the right child of $p_{v,i}$ for $1 \leq i < n_v$.
Define the path $P_v:= (p_{v,1},\dots,p_{v,n_v})$.
Similarly, let $q_{v,1}$ be the right child of $v$ and let $q_{v, i+1}$ be the left child of $q_{v,i}$ for $1 \leq i < n_v$. 
Define the path $Q_v:= (q_{v,1},\dots,q_{v,n_v})$. 
Let $G_n$ be the graph obtained from $T_n$ by adding edges between  $p_{v,i}$ and $q_{v,n_v-i+1}$ for $1 \leq i \leq n_v$.
In particular, $G_0=T_0$ consists of a single vertex.
See \cref{fig:example} for an illustration of the construction.

We will refer to the edges of $T_n$ as \emph{tree edges} and the edges of $G_n$ which are not in $T_n$ as \emph{matching edges}.
The \emph{left boundary} of $G_n$ is the path $L=(\ell_0,\dots,\ell_n)$
in $T_n$ from the root $\ell_0$ to the leftmost leaf $\ell_n$.
The \emph{right boundary} is the path $R=(r_0,\dots,r_n)$
in $T_n$ from the root $r_0$ to the rightmost leaf $r_n$.
Let $B:=V(L)\cup V(R)$ be the \emph{boundary} of $G_n$, and let $q:=\ell_0=r_0$ be the root of $T_n$. 

Note that for any vertex $v$, the subgraph of $G_n$ induced by $v$ and its descendants is isomorphic to $G_{n_v}$.
For $n\geq 1$, we could also define $G_n$ recursively by taking two copies of $G_{n-1}$, connecting their respective roots to a new root vertex, and adding a matching between the left boundary of one of the copies and the right boundary of the other.

The \emph{boundary order} $\prec_n$ is the linear ordering of $B$ given by $\ell_n\prec_n\ell_{n-1}\prec_n\cdots\prec_n\ell_1\prec_n q\prec_n r_1\prec_n\cdots\prec_n r_n$.
For $n=0$, this order consists only of $q$.
We call a (possibly one-vertex) path in $G_n$ a \emph{boundary path} if both endpoints lie in $B$.
A boundary path is an \emph{$L$-$R$ path} if it has one endpoint in $L$ and one endpoint in $R$. Unless another ordering is specified, crossing and nesting of boundary paths in $G_n$ are with respect to $\prec_n$.

Place the boundary vertices on a circle in the boundary order, and
represent each boundary path by the straight line segment joining its endpoints, using a point for a one-vertex path.
Observe that $P$ and $Q$ can cross only if both paths have at least one edge and their four endpoints are distinct.
In that case, $P$ and $Q$ cross if and only if their segments intersect in the interior of the disc.
Equivalently, $P$ and $Q$ do not cross if and only if their endpoint pairs can be joined by disjoint curves in the closed disc.
The same observation holds for any linear ordering when the vertices are placed around the circle in that order.

\begin{lemma}
    \label{lem:disjoint-boundary-paths}
    For each integer $n\geq 0$, $G_n$ contains $n+1$ pairwise vertex-disjoint $L$-$R$ paths.
\end{lemma}
\begin{proof}
    We proceed by induction on $n$. For $n=0$, take the one-vertex path at the root.
    For $n\geq 1$, each of the two recursive copies of $G_{n-1}$ contains $n$ pairwise vertex-disjoint paths joining its left and right boundaries.
    In each copy, the left and right boundaries each have $n$ vertices, so each left boundary vertex is the left endpoint of exactly one of these paths, and similarly for the right boundary.
    The matching between the copies pairs the right boundary of the left copy with the left boundary of the right copy. Each matching edge therefore joins one path in the left copy to one path in the right copy.
    This gives $n$ pairwise vertex-disjoint $L$-$R$ paths in $G_n$, with the new root being the last path.
\end{proof}
The next lemma is a direct analogue of \citep[2.2]{NSS24} and forms the heart of the proof.

\begin{lemma}[Crossing Lemma]
    \label{crossing_lemma}
    Let $n\geq0$. Let $P$ and $Q$ be boundary paths in $G_n$ with $\mathsf{dist}_{G_n}(P,Q)\geq 3$.
    Then $P$ and $Q$ do not cross in $\prec_n$.
    Moreover, if $P$ nests inside $Q$, then $P$ is the unique path in $T_n$ between its endpoints.
\end{lemma}
\begin{proof}
    We proceed by induction on $n$.

    First, we observe that if the lemma holds for paths
    with no internal boundary vertices, then it holds for all
    boundary paths.   Let $P$ and $Q$ be boundary paths in $G_n$ with $\mathsf{dist}_{G_n}(P, Q) \geq 3$. Split $P$ and $Q$ at their internal boundary vertices
    into subpaths $P_1,\dots,P_s$ and $Q_1,\dots,Q_t$, respectively,
    so that no internal vertex of any $P_i$ or $Q_j$ lies on the boundary.
    Then $\mathsf{dist}_{G_n}(P_i,Q_j)\geq 3$ for each pair $(i,j) \in \{1, \dots, s\} \times \{1, \dots, t\}$. By the lemma applied to each pair of boundary paths $(P_i, Q_j)$, we deduce that no $P_i$ crosses any $Q_j$. We claim that $P$ and $Q$ do not cross in $\prec_n$. 
    To see this, suppose that $P$ and $Q$ cross. Place the boundary vertices on a circle in the
    boundary order, and let $C_P$ be the union of the straight
    line segments joining the endpoints of $P_1,\dots,P_s$.
    Define $C_Q$ similarly using $Q_1,\dots,Q_t$.
    If $P$ and $Q$ cross, then $C_P$ and $C_Q$ intersect. Hence a straight line segment corresponding to some $P_i$
    intersects a straight line segment corresponding to some $Q_j$,
    and so $P_i$ and $Q_j$ cross, a contradiction.
    Next, suppose that $P$ nests inside $Q$, with endpoints
    $c\prec_n a\preceq_n b\prec_n d$, where $a,b$ belong to $P$.
    Then some $Q_j$ has endpoints strictly on either side of $a$.
    Since no $P_i$ crosses $Q_j$, each endpoint of every $P_i$ lies strictly between
    the endpoints of $Q_j$.
    Thus every $P_i$ nests inside $Q_j$. By the lemma applied to the pair $(P_i, Q_j)$ for each $i \in \{1, \dots, s\}$, each $P_i$ is a path in $T_n$.

    Thus we may assume for the rest of the proof that $P$ and $Q$ have no internal boundary vertices. Since $\mathsf{dist}_{G_n}(P,Q) \geq 3$, $P$ and $Q$ do not have an endpoint in common.
    
    For $n=0$, the graph $G_0$ has only one vertex, so there are no two paths at distance at least $3$.
    
    For the inductive step, let $n\geq 1$.
    Suppose that $P$ has the root $q:=r_0=\ell_0$ as an endpoint. 
    Since the only neighbours of $q$ are the boundary vertices $r_1$ and $\ell_1$, and $P$ has no internal boundary vertices, $P$ has at most one edge.
    Its endpoints coincide or are consecutive in $\prec_n$, so $Q$ cannot cross or nest inside $P$.
    Further, $P$ is the path in $T_n$ between its endpoints.
    Thus we may assume that $q$ is not an endpoint of $P$, and similarly for $Q$, and hence both $P$ and $Q$ lie in $G_n-q$.

    The graph $G_n-q$ contains two copies $G_{n-1}^{\ell}$ and $G_{n-1}^r$ of $G_{n-1}$, where the left boundary of $G_{n-1}^{\ell}$ is $(\ell_1,\dots,\ell_n)$ and the right boundary of $G_{n-1}^{r}$ is $(r_1,\dots,r_n)$. 
    Let the right boundary of $G_{n-1}^{\ell}$ be $(r_1', \dots, r_n')$, where $\ell_1 = r_1'$ is the root of $G_{n-1}^{\ell}$. Similarly, let the left boundary of $G_{n-1}^{r}$ be $(\ell_1',\dots,\ell_n')$, where $\ell_1'=r_1$ is the root of $G_{n-1}^{r}$. 

    Since $P$ is contained in $G_n-q$, $P$ can be decomposed
    into subpaths $P_i$ for $i\in\{1,\dots,s\}$, such that
    $P_i$ and $P_{i+1}$ share a vertex for each $i\in\{1,\dots,s-1\}$, and each $P_i$
    is either a boundary path in $G_{n-1}^{\ell}$ or $G_{n-1}^{r}$, or is a single matching edge
    $r_k'\ell_{n-k+1}'$ between $G_{n-1}^{\ell}$ and $G_{n-1}^{r}$.
    We decompose $Q$ into subpaths $Q_j$  for $j\in\{1,\dots,t\}$ similarly. 

    Define the linear ordering $\prec_n'$ of $B\setminus\{q\}$ by $\ell_n\prec_n'\cdots\prec_n'\ell_1\prec_n'r_n\prec_n'\cdots\prec_n'r_1$. The ordering $\prec_n'$ is obtained from $\prec_n$ by deleting $q$ and reversing the order of
    $r_1,\dots,r_n$. 
    Observe that there is a drawing 
    of $G_n-q$ obtained by placing the vertices of $G_{n-1}^{\ell}$ and $G_{n-1}^{r}$ each on disjoint circles in the boundary order, flipping $G_{n-1}^{r}$, and adding a matching on $n$ edges between $G_{n-1}^{\ell}$ and $G_{n-1}^{r}$. Note that this matching has no crossings; 
    see \cref{fig:embedding}.
    Inside each circle, represent every subpath $P_i$ or $Q_j$
    by the straight line segment joining its endpoints,
    using a point for a one-vertex path. Any pair $(P_i, Q_j)$ both contained in either $G_{n-1}^{\ell}$ or $G_{n-1}^{r}$ are  at distance at least $3$ in the corresponding copy of $G_{n-1}$, and thus by induction their endpoints do not cross in $\prec_{n-1}$. Thus, a segment representing $P_i$ does not intersect
    a segment representing $Q_j$ in the same circle.
    Represent each $P_i$ or $Q_j$ that is a single matching edge between $G_{n-1}^{\ell}$ and $G_{n-1}^{r}$ as pairwise disjoint arcs joining the two circles; see \cref{fig:embedding}.
    Let $C_P$ and $C_Q$ be the unions of the straight-line segments and arcs
    representing $P$ and $Q$, respectively. In the drawing of \cref{fig:embedding}, $C_P$ and $C_Q$ do not intersect.  Consequently, $P$ and $Q$ do not cross in $\prec_n'$.

    \begin{figure}[h]
        \centering
        \includegraphics[width=\textwidth]{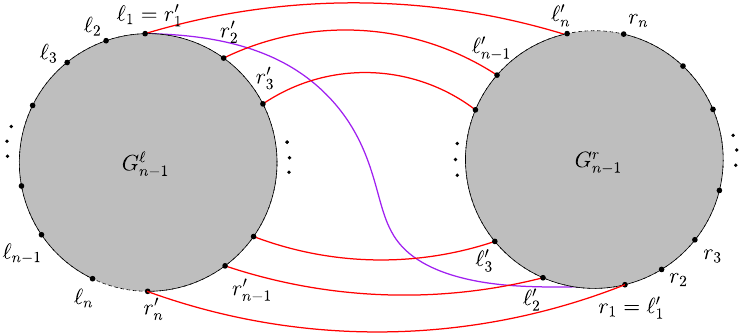}
        \caption{The drawing of $G_n-q$, with the two copies in disjoint discs and the matching edges shown in red.
        Let $D$ be the closed region bounded by the two outermost red arcs and the outer portions of the two circles.
        The purple curve joins $\ell_1$ and $r_1$ in $D$.
        Every curve in $D$ joining a vertex in $\{\ell_2,\dots,\ell_n\}$ to a vertex in $\{r_2,\dots,r_n\}$ intersects the purple curve, since the endpoints of the two curves alternate along the boundary of $D$.}
        \label{fig:embedding}
    \end{figure}

    We next show that $P$ and $Q$ cannot both be $L$-$R$ paths in $G_n$.
    Suppose otherwise.
    Then $P$ contains a subpath joining the left and right boundaries of $G_{n-1}^{\ell}$
    and another joining the left and right boundaries of $G_{n-1}^{r}$, and the same holds for $Q$. The subpaths of $P$ and $Q$ in $G_{n-1}^{\ell}$ nest in $G_{n-1}^{\ell}$ since they are paths from the left to right boundary of $G_{n-1}^{\ell}$.
    By induction in $G_{n-1}^{\ell}$, $P$ or $Q$ is the unique path between its endpoints in the copy of $T_{n-1}$ (in $G_{n-1}^{\ell}$), and hence contains $\ell_1$.
    Similarly, $P$ or $Q$ contains $r_1$.
    If $\ell_1\in V(P)$ and $r_1\in V(Q)$, then since $(\ell_1, q, r_1)$ is a three-vertex path in $G_n$, 
    we have $\mathsf{dist}_{G_n}(P,Q)\leq \mathsf{dist}_{G_n}(\ell_1,r_1)\leq 2$, a contradiction. Hence, without loss of generality assume that $\ell_1, r_1 \in V(P)$.
    Since $P$ has no internal boundary vertices, its endpoints are $\ell_1$ and $r_1$.
    In the linear ordering $\prec_n'$ given by $\ell_n\prec_n'\cdots\prec_n'\ell_1\prec_n'r_n\prec_n'\cdots\prec_n'r_1$, if $Q$ is an $L$-$R$ path in $G_n$, then $P$ crosses $Q$ in $\prec_n'$, a contradiction. See \cref{fig:embedding} for an illustration.

    We now show that $P$ and $Q$ do not cross in $\prec_n$.
    If $P$ or $Q$ is the one-vertex path, then $P$ and $Q$ do not cross.
    Otherwise, the four endpoints of $P$ and $Q$ are distinct.
    Let $a,b$ be the endpoints of $P$, and let $c,d$ be the
    endpoints of $Q$. Let $k:=|L\cap\{a,b,c,d\}|$.
    Suppose for contradiction that $k =2$ and that $P$ and $Q$ cross. Then $P$ cannot have both endpoints in $L$, and similarly $Q$ cannot have both endpoints in $L$. Thus $P$ has exactly one endpoint in $L$, and likewise for $Q$.
    This implies that both $P$ and $Q$ are $L$-$R$ paths, a contradiction. Thus $k \neq 2$. Since $P$ and $Q$ both avoid $q$, the vertices $a,b,c,d$
    belong to both $\prec_n$ and $\prec_n'$.
    Excluding $q$, $\prec_n$ and $\prec_n'$ differ only by reversing
    the right boundary.
    If $k\geq 3$, reversing the right boundary leaves the order of $a,b,c,d$
    unchanged.
    If $k\leq 1$, reversing the right boundary reverses the order of $a,b,c,d$.
    In either case, $P$ and $Q$ cross in $\prec_n$ if and only
    if $P$ and $Q$ cross in $\prec_n'$.
    Hence $P$ and $Q$ do not cross in $\prec_n$.

    Suppose that $P$ nests inside $Q$. Since $P$ and $Q$ are not both $L$-$R$ paths, we may assume
    by symmetry that $a,b\in L$, where
    $c\prec_n a\preceq_n b\prec_n d$. In particular, $c\in L$.
    Let $P'$ be the maximal subpath of $P$ with endpoint $a$
    with no internal boundary vertices in $G_{n-1}^{\ell}$. Equivalently, $P'$ is the subpath obtained by truncating $P$, starting at $a$ and ending at the first intersection point $b'$ with the boundary of $G_{n-1}^{\ell}$.
    (We allow $a=b'$ if $|V(P)| = 1$). 
    Define $Q'$ similarly, and let the endpoints of $Q'$ be $c$ and $d'$.
    Observe that if $P'\neq P$, then $b'\in\{r_2',\dots,r_n'\}$,
    since otherwise $b'$ would be an internal boundary vertex
    of $P$ in $G_n$. If $P'=P$, then $b' = b \in L$. A similar observation holds for $Q$.

    We claim that $P'$ nests inside $Q'$ with respect to $\prec_{n-1}$. Suppose for contradiction that $P'$ does not nest inside $Q'$. By induction $P'$ and $Q'$ cannot cross, so $P'$ and $Q'$ do not cross nor nest. But then $d'$ would have to appear on $L$ before $a$ in $\prec_{n-1}$, so $Q=Q'$ since $Q$ has no internal boundary vertex. But then $P$ does not nest inside $Q$, contradicting our assumption in the lemma.

    Thus, $P'$ nests inside $Q'$. Further, $\mathsf{dist}_{G_{n-1}^{\ell}}(P', Q') \geq 3$. By induction, $P'$ is the unique path between $a$ and $b'$ in the copy of $T_{n-1}$ in $G_{n-1}^{\ell}$. If $b' \in L$, then $P = P'$ and we are done, since $P$ contains no internal boundary vertex. If $b' \notin L$, then $a = \ell_1$, otherwise the $a$-$b'$-path in $T_{n-1}$ would contain another boundary vertex of $G_{n-1}^\ell$, contradicting the choice of $P'$. However, since $a \prec_n b$ and $b \in L$, this forces $b = \ell_1$ or $b = q$. The latter is impossible since we have established both $P$ does not contain $q$. Thus $b = \ell_1$ and $P$ is the one-vertex path. Consequently $P$ is the unique path in $T_n$ between its endpoints, as required.
 \qedhere
\end{proof}

\begin{corollary}
    \label{cor:leftrightpaths}
    Let $P$ and $Q$ be two $L$-$R$ paths in $G_n$ with $\mathsf{dist}_{G_n}(P,Q)\geq 3$.
    Then $P$ or $Q$ contains the root of $T_n$.
\end{corollary}
\begin{proof}
    By the \nameref{crossing_lemma}, $P$ and $Q$ do not cross.
    As $P$ and $Q$ are $L$-$R$ paths, one nests inside the other.
    We may suppose that $P$ nests inside $Q$.
    Then the \nameref{crossing_lemma} implies that $P$ is the unique path in $T_n$ between its endpoints.
    Thus $P$ contains the root.
\end{proof}
We now prove \cref{cteg1}, specifying that our construction is a graph with the right properties.

\begin{lemma}
    \label{lem:degree-five-counterexample}
    For every integer $m, \ell \geq 1$, there exists an integer $n:= n(m, \ell)$ such that $G_n$ has maximum degree $5$ and, with $S=L$ and $T=R$, satisfies the following.
    \begin{itemize}
        \item $G_n$ does not have three paths between $S$ and $T$, pairwise at distance at least $3$;
        \item $G_n$ does not contain a set $X \subseteq V(G_n)$ with $|X| \leq m$ such that every path between $S$ and $T$ contains a vertex at distance at most $\ell$ from some vertex of $X$.
    \end{itemize}
\end{lemma}
\begin{proof}
    Choose an integer $n > m6^{\ell}$. Let $L$ and $R$ be the left and right boundaries of $G_n$ respectively.
    By \cref{lem:disjoint-boundary-paths}, $G_n$ contains $n+1$ pairwise vertex-disjoint $L$-$R$ paths.

    As the maximum degree of $G_n$ is at most $5$, every ball of radius $\ell$ has at most $6^\ell$ 
    vertices.
    Hence the union of at most $m$ such balls meets at most $m6^\ell$ of these pairwise vertex-disjoint paths.
    Since $n>m6^\ell$, at least one $L$-$R$ path remains after removing the union of at most $m$ balls of radius $\ell$.
    Thus $L$ and $R$ in $G_n$ cannot be separated by removing at most $m$ balls of radius $\ell$.

    Suppose that $G_n$ contains three $L$-$R$ paths pairwise at distance at least $3$.
    By \cref{cor:leftrightpaths}, at least two of these paths contain the root, and hence the paths cannot be pairwise at distance at least $3$, a contradiction that completes our proof.
\end{proof}

We now explain how to modify our counterexample to prove \cref{cteg2}.

\begin{lemma}
    For every integer $m, \ell \geq 1$, there exists a graph $G_n'$ 
    with maximum degree $3$ and sets $S, T \subseteq V(G_n')$ such that:
    \begin{itemize}
        \item $G_n'$ does not have three paths between $S$ and $T$, pairwise at distance at least $9$;
        \item $G_n'$ does not contain a set $X \subseteq V(G_n')$ with $|X| \leq m$ such that every path between $S$ and $T$ contains a vertex at distance at most $\ell$ from some vertex of $X$.
    \end{itemize}
\end{lemma}
\begin{proof}
    Choose an integer $n>m4^\ell$. We obtain $G_n'$ by replacing each vertex $v$ of $G_n$ with a three-vertex path, assigning at most two edges incident with $v$ to each endpoint and at most one to the middle vertex.
    
    More precisely, for each $v\in V(G_n)$, let $A_v=(x_v,y_v,z_v)$ be a three-vertex path, with these paths pairwise vertex-disjoint. Let $E_v$ be the set of edges of $G_n$ incident with $v$. Choose an assignment $\rho_v\colon E_v\to V(A_v)$ such that $|\rho_v^{-1}(x_v)|\leq 2$, $|\rho_v^{-1}(y_v)|\leq 1$, and $|\rho_v^{-1}(z_v)|\leq 2$. This is possible since $|E_v|=\deg_{G_n}(v)\leq 5$.
    Define $G_n'$ by $V(G_n') = \bigcup_{v\in V(G_n)} \{x_v,y_v,z_v\}$ and $E(G_n') = \bigcup_{v\in V(G_n)} \{x_vy_v,y_vz_v\}
            \cup \{\rho_u(uv)\rho_v(uv)\mid uv\in E(G_n)\}$.
   
    Note that each vertex of $G_n'$ has degree at most $3$. 

    Let $S:=\bigcup_{v\in V(L)}V(A_v)$ and $T:=\bigcup_{v\in V(R)}V(A_v)$. By \cref{lem:disjoint-boundary-paths}, $G_n$ contains $n+1$ pairwise vertex-disjoint $L$-$R$ paths. Given an $L$-$R$ path $(v_0,\dots,v_k)$ of $G_n$, observe that there is a path of $G_n'$ with each vertex contained in $\bigcup_{i \in \{0, \dots, k\}} A_{v_i}$ from $S$ to $T$. Since the sets $\{A_v: v \in V(G_n)\}$ are disjoint, we deduce that there are $n+1$ pairwise vertex-disjoint $S$-$T$ paths in $G_n'$. Conversely, given a path $P'$ in $G_n'$, we may contract each $A_v$ back into the vertex $v$.
    The resulting walk in $G_n$ from $L$ to $R$ contains an $L$-$R$ path on the same endpoints. 
    Let $P'$ and $Q'$ be two $S$-$T$ paths in $G_n'$, and let $P$ and $Q$ be the corresponding $L$-$R$ paths in $G_n$. Let $r'=\mathsf{dist}_{G_n'}(P',Q')$ and $r=\mathsf{dist}_{G_n}(P,Q)$. Since each path $A_v$ 
    has length at most $2$, we have $r'\leq r+2(r+1)$. In particular, if $r'\geq 9$, then $r\geq 3$.

    Suppose three $S$-$T$ paths in $G_n'$ are pairwise at distance at least $9$. Their corresponding $L$-$R$ paths in $G_n$ are pairwise at distance at least $3$. By \cref{cor:leftrightpaths}, two of these contain the root $q$, so the corresponding paths in $G_n'$ both meet $A_q$ and are at distance at most $2$, a contradiction.

    Since every vertex of $G_n'$ has degree at most $3$, every ball of radius $\ell$ has at most $4^\ell$ vertices.
    The union of at most $m$ such balls contains at most $m4^\ell$ vertices, so it meets at most $m4^\ell$ of the $n+1$ pairwise vertex-disjoint $S$-$T$ paths. Since $n>m4^\ell$, at least one $S$-$T$-path then remains after removing the union of at most $m$ balls of radius $\ell$. Thus $S$ and $T$ in $G_n'$ cannot be separated by removing at most $m$ balls of radius $\ell$, as required.
\end{proof}

\subsection*{Acknowledgements}

Research partially completed at the workshop `\href{https://www.matrix-inst.org.au/events/global-structure-and-geometry-of-graphs/}{Global Structure and Geometry of Graphs}' at MATRIX in Creswick, Australia, April 2026. \cref{conj:bdd-weak-coarse-menger} was asked by Raphael Steiner at the `\href{https://www.matrix-inst.org.au/events/global-structure-and-geometry-of-graphs/}{Global Structure and Geometry of Graphs}' workshop, and the authors resolved the conjecture there.

\subsection*{AI declaration}
The authors did not make use of AI in the preparation of this manuscript. 

\bibliographystyle{DavidNatBibStyle}
\bibliography{sample}

\end{document}